\documentclass[11pt,a4paper,reqno]{amsart}
\usepackage[T1]{fontenc}
\usepackage{lmodern}
\usepackage{amssymb,mathtools,booktabs}
\usepackage[margin=30mm,top=29mm,bottom=31mm,headheight=14pt,headsep=14pt]{geometry}
\usepackage[expansion=false]{microtype}
\usepackage{xcolor}
\definecolor{linkblue}{RGB}{24,60,102}
\usepackage[colorlinks=true,allcolors=linkblue]{hyperref}
\allowdisplaybreaks
\numberwithin{equation}{section}
\theoremstyle{plain}
\newtheorem{theorem}{Theorem}[section]
\newtheorem{proposition}[theorem]{Proposition}
\newtheorem{lemma}[theorem]{Lemma}
\newtheorem{corollary}[theorem]{Corollary}
\theoremstyle{remark}

\hypersetup{
  pdftitle={Van Hamme-type reduction polynomials: arithmetic and asymptotics},
  pdfauthor={Chatchawan Panraksa},
  pdfsubject={Reduction polynomials for hypergeometric supercongruences},
  pdfkeywords={reduction polynomial, coefficient congruence, recurrence, hypergeometric function, singularity analysis, supercongruence}
}

\title[Van Hamme-type reduction polynomials]
{Van Hamme-type reduction polynomials:\\ arithmetic and asymptotics}

\author{Chatchawan Panraksa}
\address{Applied Mathematics Program, Mahidol University International College,\newline\hspace*{\parindent}
Salaya, Nakhon Pathom 73170, Thailand}
\email{chatchawan.pan@mahidol.ac.th}

\urladdr{\href{https://orcid.org/0000-0003-0692-5453}{0000-0003-0692-5453}}
\date{August 30, 2026}

\begin{document}

\begin{abstract}
For $n\geq1$, consider finite sums with summand
$(4k+1)^{2n+1}(-64)^{-k}\binom{2k}{k}^3$.
A known polynomial reduction expresses each sum as a boundary term
and $a_{2n+1}$ times the corresponding sum with linear weight $4k+1$.
The boundary term is determined by a monic even polynomial
$P_n\in\mathbb Z[x^2]$ of degree $2n-2$.
We determine every coefficient of $P_n$ modulo $16$ and obtain explicit
congruences modulo $64$ for both $a_{2n+1}$ and $4P_n(1)$.
Exact recurrences lead to differential equations for the associated
exponential generating functions.  With $a_1=1$, we give a product formula
in Gauss hypergeometric functions for the generating function of $a_{2n+1}$
and an integral formula for that of $4P_n(1)$.
These representations imply
$(-1)^na_{2n+1}>0$ and, with $m=2n+1$,
\[
  (-1)^na_m
  =m!\left(\frac4\pi\right)^m m^{-3/2}
  \left(1+\frac{3}{8m}+O(m^{-2})\right)
  \qquad(n\to\infty).
\]
Thus the same reduction determines coefficient arithmetic and the
signs and growth of the residual coefficients $a_{2n+1}$.
As a secondary application, exact boundary evaluations and refined
binomial congruences give Bernoulli-number corrections modulo
$p^{3r+4}$ for sums truncated at $k=(p^r-1)/2$ and $k=p^r-1$,
where $p\geq5$ is prime and $r\geq1$.
The underlying reduction, scalar sequences, and exact boundary
identities are known; our contributions are the coefficient laws and
the analytic description of the residual coefficients.
\end{abstract}

\maketitle

\section{Introduction}\label{sec:introduction}

The polynomial reduction for Van Hamme's (B.2) family expresses each
odd-weight summand as a telescoping difference and a scalar multiple
of the linear-weight summand.  The resulting polynomials and scalars invite questions
of their own: how do the polynomial coefficients vary with the weight,
and what governs the signs and growth of the residual scalar sequence?
We answer these questions through a uniform coefficient congruence
and explicit generating functions.

Hou, Mu, and Zeilberger established the reduction, an integral
auxiliary polynomial $q_m$, the sequences denoted here by $a_m$ and
$c_m$, and a prime-level congruence modulo
$p^4$~\cite[equation~(3.7) and Theorems~3.3--3.4]{HouMuZeilberger2021}.
Our starting point is this known reduction, in an equivalent
monic-even normalization.  The coefficient laws and analytic results
proved here are not given in their work.

For an even polynomial $P$, define
\[
  (\mathcal RP)(u)
  =\frac{(u+1)^3P(u+2)+(u-1)^3P(u-2)}{2}.
\]
For $n\geq1$, let $P_n\in\mathbb Z[x^2]$ be the unique monic polynomial
of degree $2n-2$ such that
\[
  (\mathcal RP_n)(u)=u^{2n+1}-a_{2n+1}u.
\]
Proposition~\ref{prop:canonical-reduction} proves existence and
uniqueness and identifies $P_n$ with a shift of $q_{2n+1}$.
We use this equivalent monic-even form to expose the coefficient
lattice.
Write
\[
  P_n(x)=\sum_{j=0}^{n-1}p_{n,j}x^{2j},
  \qquad
  c_{2n+1}=4P_n(1),
\]
with $a_1=1$ and $c_1=0$, and set
\[
  A(t)=\sum_{n\geq0}a_{2n+1}\frac{t^{2n+1}}{(2n+1)!},
  \qquad
  E(t)=\sum_{n\geq0}c_{2n+1}\frac{t^{2n+1}}{(2n+1)!}.
\]
For $X=\tanh(2t)$, define the analytic germs
\begin{align*}
  C(t)&=(\cosh(2t))^{-1/4}
  {}_2F_1\!\left(\frac18,\frac38;\frac12;X^2\right),\\
  S(t)&=(\cosh(2t))^{-1/4}\frac{X}{2}
  {}_2F_1\!\left(\frac58,\frac78;\frac32;X^2\right),
\end{align*}
using the fourth-root branch with value $1$ at $t=0$.

The main theorem gives both the coefficient residues and the analytic
behavior of the associated scalar sequences.

\begin{theorem}\label{thm:main}
For $n\geq1$ and $0\leq j<n$,
\[
  p_{n,j}\equiv(-3)^{n-1-j}\pmod{16}.
\]
Consequently,
\[
  c_{2n+1}\equiv1-(-3)^n\pmod{64},
  \qquad
  a_{2n+1}\equiv
  1-\frac{9^n-(-3)^n}{3}\pmod{64}.
\]
The generating functions satisfy
\[
  A(t)=C(t)S(t),
  \qquad
  E(t)=2\int_0^t\cosh s\,
  \bigl(S(t)C(s)-C(t)S(s)\bigr)^2\,ds.
\]
Finally, $(-1)^na_{2n+1}>0$ for $n\geq0$, and, with $m=2n+1$,
\[
  (-1)^na_m
  =m!\left(\frac4\pi\right)^m m^{-3/2}
  \left(1+\frac{3}{8m}+O(m^{-2})\right)
  \qquad(n\to\infty).
\]
\end{theorem}

The first assertion controls the complete reduction polynomial modulo
$16$, uniformly in its degree; both scalar congruences follow from
this single coefficient law.  The analytic formulas answer a different
question about the known residual sequence: they determine its sign
at every odd weight and its growth as the weight tends to infinity,
including the first relative correction.

The proof begins with the unitriangular action of $\mathcal R$ on even
monomials.  Its reduction modulo $16$ gives the coefficient law, while
exact triangular recurrences lead to differential equations for the
generating functions.  The third-order homogeneous equation is the
symmetric square of a second-order equation, which gives the product
$A=CS$ and the Green-kernel formula.  After the substitution $t=ix$,
positivity of the nonzero coefficients of the transformed solutions
proves the sign law;
the dominant singularities of $-iA(ix)$ at $x=\pm\pi/4$ give the
two-term asymptotic.

For context, put
\[
  t_k=(-1)^k\left(\frac{(1/2)_k}{k!}\right)^3
      =\frac{1}{(-64)^k}\binom{2k}{k}^{\!3}
  \qquad(k\geq0).
\]
Van Hamme conjectured the base congruence for the sums of
$(4k+1)t_k$~\cite[p.~226, (B.2)]{VanHamme1997}.
Mortenson proved it~\cite[Section~5]{Mortenson2008}, and Zudilin gave a
Wilf--Zeilberger proof~\cite[Theorem~1]{Zudilin2009}.
Sun sharpened the base congruence modulo
\(p^4\)~\cite[Theorem~1.1]{Sun2012Refinement}.
Guo proposed an odd-weight extension~\cite[Conjecture~1.1]{Guo2017Generalizations};
prime-power extensions and related $q$-congruences appear in
Guo~\cite[Corollary~1.3]{Guo2018QAnalogue},
Guo~\cite[Theorem~1.2]{Guo2019Common}, and
Gu--Guo~\cite[Theorem~1.1]{GuGuo2020TwoConjectures}.
Guo proved the full conjecture by a $q$-microscope
argument~\cite[Theorem~1.2 and its $q\to1$ specialization]{Guo2020B2QMicroscope}.
These works establish Guo's conjectured odd-weight congruences and
related $q$-analogues.  Our main results concern the coefficient
arithmetic and scalar asymptotics of the reduction underlying this
congruence theory.

The same telescoping identity gives exact half- and full-range boundary
terms.
Combining them with Carlitz's refinements of Morley's and Glaisher's
congruences~\cite[equations~(3.1) and (4.2)]{Carlitz1953Glaisher}
and Cai's prime-power quotient congruences~\cite[Corollary~3 and
Theorem~3]{Cai2002EulerQuotients} yields Bernoulli refinements modulo
$p^{3r+4}$.
This application is secondary: the boundary identities and binomial
quotient inputs are known, and the cubic formula is a specialization
of the all-weight result.  In the cubic case, Jana and Kalita proved
Guo's conjecture~\cite{JanaKalita2021}, Jana and Karmakar generalized
the underlying finite identity~\cite{JanaKarmakar2025}, and Karmakar
and Jana established its $q$-analogue~\cite[Theorem~2.1; version of
2 June 2026]{KarmakarJana2026}.  The latter paper also records initial
scalar values, but not their sign law or asymptotic.

We develop the reduction polynomials and their arithmetic first, then
derive the differential and asymptotic results, and finally treat the
prime-power application.
\section{Reduction polynomials}\label{sec:reduction-polynomials}

Specializing Hou--Mu--Zeilberger's equation~(3.7) to the cubic,
step-two case and even auxiliary degrees gives the operator
$\mathcal R$~\cite[equation~(3.7)]{HouMuZeilberger2021}.
The next lemma isolates the unitriangular structure of its shifted
monic-even form.

\begin{lemma}\label{lem:reduction-monomials}
For $j\geq0$,
\[
  (\mathcal R x^{2j})(u)
  =u^{2j+3}+\bigl(8j(j+1)+3\bigr)u^{2j+1}+R_j(u)
  \in u\mathbb Z[u^2],
\]
where $R_0=0$ and $\deg R_j\leq2j-1$ for $j\geq1$.  Moreover,
\[
  (\mathcal R x^{2j})(u)
  \equiv u^{2j+3}+3u^{2j+1}
  \pmod{16\mathbb Z[u]}.
\]
For $n\geq1$, the coefficient map
\[
  P\longmapsto
  \bigl([u^{2r+1}](\mathcal RP)(u)\bigr)_{r=1}^n
\]
has an upper unitriangular matrix in the increasing-degree monomial
bases and hence is a
$\mathbb Z$-module isomorphism from
$\{P\in\mathbb Z[x^2]\bigm|\deg_xP\leq2n-2\}$ onto $\mathbb Z^n$.
\end{lemma}

\begin{proof}
Set
\[
  f_j(u)=(u+1)^3(u+2)^{2j}.
\]
Since $f_j(-u)=-(u-1)^3(u-2)^{2j}$, the polynomial
$(\mathcal R x^{2j})(u)$ is the odd part of $f_j(u)$ and therefore
belongs to $u\mathbb Z[u^2]$.  Its two highest coefficients are
\[
  [u^{2j+3}]\,\mathcal R x^{2j}=1
\]
and
\[
  \begin{aligned}
  [u^{2j+1}]\,\mathcal R x^{2j}
  &=3+12j+4\binom{2j}{2}\\
  &=8j(j+1)+3.
  \end{aligned}
\]
When $j=0$, the identity is
$(\mathcal R1)(u)=u^3+3u$, so $R_0=0$.

For the coefficientwise congruence, write
\[
  (u+2)^{2j}
  =\sum_{q=0}^{2j}2^q\binom{2j}{q}u^{2j-q}.
\]
If an odd-degree term has degree at most $2j-5$, then its contribution from a
monomial $u^a$ of $(u+1)^3$ has $q-a\geq5$, hence $q\geq5$ and is
divisible by $2^5$.  Only the degrees $2j-1$ and $2j-3$ require
separate treatment.  For \(j\geq1\), interpret out-of-range binomial
coefficients as zero.  Then
\[
  \begin{aligned}
  [u^{2j-1}]\,\mathcal R x^{2j}
  &=4j+12\binom{2j}{2}
    +24\binom{2j}{3}+16\binom{2j}{4}\\
  &=\frac{16j^2(2j^2+1)}{3}.
  \end{aligned}
\]
The quotient after the factor $16$ is integral: if $3\nmid j$, then
$2j^2+1\equiv0\pmod3$.  For \(j\geq2\), also
\[
  [u^{2j-3}]\,\mathcal R x^{2j}
  \equiv8\binom{2j}{3}\pmod{16},
\]
and
\[
  \binom{2j}{3}
  =2\,\frac{j(j-1)(2j-1)}{3}
\]
is even.  Finally, $8j(j+1)$ is divisible by $16$.  These divisibilities
prove the congruence.

Relative to the ordered bases
\[
  1,x^2,\ldots,x^{2n-2}
  \quad\text{and}\quad
  u^3,u^5,\ldots,u^{2n+1},
\]
the displayed leading term makes the coefficient matrix upper triangular with
every diagonal entry equal to $1$.  It is consequently invertible over
$\mathbb Z$.
\end{proof}

For a sequence \(F(k)\), write
\(\Delta_kF(k)=F(k+1)-F(k)\).

\par\medskip

\begin{proposition}\label{prop:canonical-reduction}
For $n\geq1$, there are unique
$a_{2n+1}\in\mathbb Z$ and monic $P_n\in\mathbb Z[x^2]$ with
$\deg_xP_n=2n-2$ such that
\begin{equation}\label{eq:canonical-reduction}
  (\mathcal RP_n)(u)=u^{2n+1}-a_{2n+1}u.
\end{equation}
Moreover,
\begin{equation}\label{eq:a-c-evaluations}
  a_{2n+1}=1-4P_n(3),
  \qquad
  c_{2n+1}=4P_n(1).
\end{equation}
For $k\geq0$,
\begin{equation}\label{eq:canonical-telescope}
  \bigl((4k+1)^{2n+1}-a_{2n+1}(4k+1)\bigr)t_k
  =\Delta_k\!\left(-32k^3P_n(4k-1)t_k\right).
\end{equation}
\end{proposition}

\begin{proof}
By Lemma~\ref{lem:reduction-monomials}, there is a unique polynomial
$P_n\in\mathbb Z[x^2]$ with $\deg_xP_n\leq2n-2$ whose image has
coefficient $1$ at $u^{2n+1}$ and coefficient $0$ at each of
$u^3,u^5,\ldots,u^{2n-1}$.  Its top coefficient is $1$, and the only
remaining possible term in its image is linear.  This gives the
reduction identity~\eqref{eq:canonical-reduction} and proves uniqueness of both $P_n$ and
$a_{2n+1}$.

Putting $u=1$ in the reduction identity~\eqref{eq:canonical-reduction}
gives
\[
  4P_n(3)=1-a_{2n+1},
\]
which is the first evaluation formula
in~\eqref{eq:a-c-evaluations}.  Using
\[
  \frac{t_{k+1}}{t_k}
  =-\frac{(2k+1)^3}{8(k+1)^3},
\]
we obtain
\[
  \begin{aligned}
  \frac{\Delta_k\!\left(-32k^3P_n(4k-1)t_k\right)}{t_k}
  ={}&4(2k+1)^3P_n(4k+3)\\
     &+32k^3P_n(4k-1).
  \end{aligned}
\]
The right-hand side is $(\mathcal RP_n)(4k+1)$, so the reduction
identity~\eqref{eq:canonical-reduction} gives the telescoping
identity~\eqref{eq:canonical-telescope}.

Hou--Mu--Zeilberger obtain, for odd $m$,
\[
  \bigl((4k+1)^m-a_m^{\mathrm{HMZ}}(4k+1)\bigr)t_k
  =\Delta_k\!\left(32k^3q_m(4k)t_k\right)
\]
and define $c_m=-4q_m(2)$ in the proof of their
Theorem~3.4~\cite[Theorems~3.3--3.4]{HouMuZeilberger2021}.
Set $m=2n+1$ and put
\[
  \widetilde P_n(x)=-q_{2n+1}(x+1).
\]
For $r=3$, $\alpha=1/2$, and $D=2$, their equations~(3.6)--(3.7)
specialize to
\[
  \widetilde x_s(v)=-(v-1)^s,\qquad
  \widetilde p_s(u)=
  \frac{(u+1)^3(u+2)^s+(u-1)^3(u-2)^s}{2}.
\]
In particular, $\widetilde p_{2j}=\mathcal R x^{2j}$.
Their reduction of an odd $m$ uses the degrees
$s=m-3,m-5,\ldots,0$ with integral multipliers; the first multiplier
is $1$ because $\widetilde p_{m-3}$ is monic.
Thus $q_m(v)$ is an integral combination of these $-(v-1)^s$ with
leading coefficient $-1$.
It follows that $-q_{2n+1}(x+1)$ belongs to $\mathbb Z[x^2]$,
has degree $2n-2$, and is monic
\cite[equations~(3.6)--(3.7) and the proof of Theorem~3.3]{HouMuZeilberger2021}.
Reversing the term-ratio calculation above converts their telescoping
identity into
\[
  (\mathcal R\widetilde P_n)(u)
  =u^{2n+1}-a_{2n+1}^{\mathrm{HMZ}}u.
\]
Uniqueness gives
$\widetilde P_n=P_n$ and
$a_{2n+1}^{\mathrm{HMZ}}=a_{2n+1}$, hence
\[
  q_{2n+1}(x)=-P_n(x-1).
\]
Evaluation at $x=2$ gives $c_{2n+1}=4P_n(1)$.
Thus $P_n$ and both scalar sequences agree with the HMZ construction
after this shift.
\end{proof}

Table~\ref{tab:first-polynomials} records the first three reductions.
It also illustrates the two evaluation formulas
\eqref{eq:a-c-evaluations}.
\begin{table}[ht]
\centering
\caption{The first reduction polynomials and scalar values.}
\label{tab:first-polynomials}
\begin{tabular}{clrr}
\toprule
$n$ & $P_n(x)$ & $a_{2n+1}$ & $c_{2n+1}$ \\
\midrule
1 & $1$ & $-3$ & $4$ \\
2 & $x^2-19$ & $41$ & $-72$ \\
3 & $x^4-51x^2+777$ & $-1595$ & $2908$ \\
\bottomrule
\end{tabular}
\end{table}
\section{Coefficient congruences and recurrences}\label{sec:arithmetic}

The two-diagonal congruence in
Lemma~\ref{lem:reduction-monomials} determines every coefficient of the
canonical polynomial modulo $16$.

\begin{theorem}\label{thm:coefficient-law}
For $n\geq1$, write
\[
  P_n(x)=\sum_{j=0}^{n-1}p_{n,j}x^{2j}.
\]
For $0\leq j\leq n-1$,
\begin{equation}\label{eq:coefficient-law}
  p_{n,j}\equiv(-3)^{n-1-j}
  \equiv1-4(n-1-j)\pmod{16}.
\end{equation}
Equivalently,
\begin{equation}\label{eq:polynomial-law}
  P_n(x)\equiv
  \sum_{j=0}^{n-1}(-3)^{n-1-j}x^{2j}
  =\frac{x^{2n}-(-3)^n}{x^2+3}
  \pmod{16\mathbb Z[x]}.
\end{equation}
Moreover,
\begin{align}
  c_{2n+1}&\equiv1-(-3)^n\pmod{64},
    \label{eq:c-mod64}\\
  a_{2n+1}&\equiv
  1-\frac{9^n-(-3)^n}{3}\pmod{64}.
    \label{eq:a-mod64}
\end{align}
\end{theorem}

\begin{proof}
Modulo $16$, Lemma~\ref{lem:reduction-monomials} gives
\[
  (\mathcal RP_n)(u)
  \equiv
  \sum_{j=0}^{n-1}p_{n,j}
  \bigl(u^{2j+3}+3u^{2j+1}\bigr).
\]
For $1\leq\ell\leq n-1$, comparison of the coefficient of
$u^{2\ell+1}$ with the reduction identity~\eqref{eq:canonical-reduction}
gives
\[
  p_{n,\ell-1}+3p_{n,\ell}\equiv0\pmod{16}.
\]
The top coefficient is $p_{n,n-1}=1$, so downward induction proves the
coefficient congruence~\eqref{eq:coefficient-law}.  Its second residue
formula follows from
\[
  (-3)^r=(1-4)^r\equiv1-4r\pmod{16}.
\]
Summing the geometric polynomial proves the polynomial
congruence~\eqref{eq:polynomial-law}.

The congruence is coefficientwise, so it remains valid at every integer
argument.  At $x=1$ and $x=3$, the finite geometric sums give
\[
  P_n(1)\equiv
  \sum_{r=0}^{n-1}(-3)^r
  =\frac{1-(-3)^n}{4}\pmod{16}
\]
and
\[
  P_n(3)\equiv
  \sum_{j=0}^{n-1}(-3)^{n-1-j}9^j
  =\frac{9^n-(-3)^n}{12}\pmod{16}.
\]
The displayed quotients are integers.  Multiplying by $4$ and applying
the evaluation formulas~\eqref{eq:a-c-evaluations} yield the scalar
congruences~\eqref{eq:c-mod64} and~\eqref{eq:a-mod64}.
\end{proof}

Thus every $p_{n,j}$ is odd.  If $d$ is odd, then
$d^{2j}\equiv1\pmod4$ and $p_{n,j}\equiv1\pmod4$, so
$P_n(d)\equiv n\pmod4$.
Reducing the scalar congruences modulo $16$ gives
\[
  a_{2n+1}\equiv1-4n\pmod{16},
  \qquad
  c_{2n+1}\equiv4n\pmod{16}.
\]

To derive recurrences, introduce two linear functionals.

\begin{lemma}\label{lem:reduction-functionals}
Every $F\in u\mathbb Q[u^2]$ has a unique decomposition
\begin{equation}\label{eq:odd-direct-sum}
  F=\mathcal RQ+\beta u,
  \qquad Q\in\mathbb Q[x^2],\quad\beta\in\mathbb Q.
\end{equation}
For $\lambda\in\mathbb C$, define $\alpha(F)=\beta$ and
$\varepsilon_\lambda(F)=Q(\lambda)$.
For $n\geq1$,
\begin{equation}\label{eq:functionals-on-powers}
  \alpha(u^{2n+1})=a_{2n+1},
  \qquad
  \varepsilon_\lambda(u^{2n+1})=P_n(\lambda).
\end{equation}
\end{lemma}

\begin{proof}
Given an odd polynomial $F$, apply the unitriangular isomorphism in
Lemma~\ref{lem:reduction-monomials} to match all its coefficients of
$u^3,u^5,\ldots$ by the unique polynomial \(\mathcal RQ\).  The
difference is a scalar multiple of $u$, which proves existence in the
direct-sum decomposition~\eqref{eq:odd-direct-sum}.  If \(\mathcal RQ\) were linear,
unitriangularity would force $Q=0$; hence the sum is direct and the
decomposition is unique.  The reduction identity~\eqref{eq:canonical-reduction}
is equivalent to
\[
  u^{2n+1}=\mathcal RP_n+a_{2n+1}u,
\]
which gives the functional identities~\eqref{eq:functionals-on-powers}.
\end{proof}

For a sequence $v=(v_j)_{j\geq0}$ and $n\geq0$, define
\[
\begin{aligned}
  \mathcal T_n(v)
  ={}&\sum_{j=0}^{n}\binom{2n}{2j}4^j
  \bigl(v_{n-j+1}+3v_{n-j}\bigr)\\
  &+2\sum_{j=0}^{n-1}\binom{2n}{2j+1}4^j
  \bigl(3v_{n-j}+v_{n-j-1}\bigr),
\end{aligned}
\]
where the second sum is empty when $n=0$.

\begin{proposition}\label{prop:triangular-recurrences}
Let $\lambda\in\mathbb C$.
For $n\geq0$,
\[
  \mathcal T_n(v)=
  \begin{cases}
    \lambda^{2n},
      &v_0=0\text{ and }v_j=P_j(\lambda)\quad(j\geq1),\\
    0,
      &v_j=a_{2j+1}\quad(j\geq0),\\
    4,
      &v_0=0\text{ and }v_j=c_{2j+1}\quad(j\geq1),
  \end{cases}.
\]
Each recurrence determines $v_{n+1}$ with coefficient $1$.
\end{proposition}

\begin{proof}
Let $D=\partial_t$.  The subscript $x$ indicates that $\mathcal R$ acts
on the $x$-polynomial.  Direct expansion gives
\begin{equation}\label{eq:exponential-reduction}
  \mathcal R_x\cosh(tx)
  =\cosh(2t)(D^3+3D)\sinh(tu)
   +\sinh(2t)(3D^2+1)\sinh(tu).
\end{equation}
Indeed, the right-hand side is one half of
\[
  e^{2t}(D+1)^3\sinh(tu)
  +e^{-2t}(D-1)^3\sinh(tu),
\]
and expansion into exponentials gives the two shifted terms in
\(\mathcal R_x\cosh(tx)\).

Applying $\varepsilon_\lambda$ to the exponential reduction
identity~\eqref{eq:exponential-reduction}
replaces its left-hand side by $\cosh(\lambda t)$ and
$\varepsilon_\lambda(\sinh(tu))$ by
\[
  \sum_{j\geq1}P_j(\lambda)
  \frac{t^{2j+1}}{(2j+1)!}.
\]
Applying $\alpha$ makes the left-hand side zero and replaces
$\sinh(tu)$ by
\[
  \sum_{j\geq0}a_{2j+1}
  \frac{t^{2j+1}}{(2j+1)!}.
\]
Finally, four times $\varepsilon_1$ gives the series with coefficients
$c_{2j+1}$ and changes the forcing to $4\cosh t$.

For an arbitrary sequence $v$, put
\[
  V(t)=\sum_{j\geq0}v_j\frac{t^{2j+1}}{(2j+1)!}.
\]
Normalized coefficient extraction from the exponential reduction
identity~\eqref{eq:exponential-reduction} gives
\[
  (2n)![t^{2n}]
  \bigl\{\cosh(2t)(V'''+3V')
  +\sinh(2t)(3V''+V)\bigr\}
  =\mathcal T_n(v).
\]
The three forcings just obtained have normalized coefficients
$\lambda^{2n}$, $0$, and $4$, respectively.  This proves all three
recurrences.  The only occurrence of $v_{n+1}$ is the $j=0$ term of the
first sum, where its coefficient is $1$.
\end{proof}

For example, the scalar recurrence with $v_j=a_{2j+1}$ starts with
\[
  a_3+3a_1=0,\qquad a_5+19a_3+16a_1=0.
\]
Since $a_1=1$, it gives $a_3=-3$ and $a_5=41$, as in
Table~\ref{tab:first-polynomials}.
\section{Generating functions and Green kernels}\label{sec:generating-functions}

For $\lambda\in\mathbb C$, define
\[
  G_\lambda(t)=
  \sum_{n\geq1}P_n(\lambda)\frac{t^{2n+1}}{(2n+1)!},
\]
and recall
\[
  A(t)=\sum_{n\geq0}a_{2n+1}\frac{t^{2n+1}}{(2n+1)!},
  \qquad
  E(t)=
  \sum_{n\geq0}c_{2n+1}\frac{t^{2n+1}}{(2n+1)!}.
\]
Initially these generating functions are formal; the formulas below
prove their local convergence.

Let $D=\partial_t$ and define the differential operator $\mathcal L$ by
\begin{equation}\label{eq:L-operator}
  (\mathcal LF)(t)
  =e^{2t}(D+1)^3F(t)+e^{-2t}(D-1)^3F(t).
\end{equation}

\begin{proposition}\label{prop:evaluation-odes}
In $\mathbb Q[\lambda][[t]]$,
\begin{equation}\label{eq:G-forced-L}
  \mathcal LG_\lambda=2\cosh(\lambda t),
  \qquad
  G_\lambda^{(j)}(0)=0\quad(0\leq j\leq2).
\end{equation}
Moreover,
\begin{equation}\label{eq:A-calC-specializations}
  A(t)=\sinh t-4G_3(t),
  \qquad
  E(t)=4G_1(t),
\end{equation}
so
\[
  \mathcal LA=0,
  \qquad
  \mathcal LE=8\cosh t.
\]
Dividing the equations for $A$ and $G_\lambda$ by $2\cosh(2t)$ gives
\begin{equation}\label{eq:A-normalized-ode}
  A'''+3\tanh(2t)A''+3A'+\tanh(2t)A=0,
  \qquad
  (A(0),A'(0),A''(0))=(0,1,0),
\end{equation}
and
\begin{equation}\label{eq:G-normalized-ode}
  G_\lambda'''+3\tanh(2t)G_\lambda''
  +3G_\lambda'+\tanh(2t)G_\lambda
  =\frac{\cosh(\lambda t)}{\cosh(2t)}.
\end{equation}
\end{proposition}

\begin{proof}
The exponential reduction identity~\eqref{eq:exponential-reduction} can
be written
\[
  \mathcal R_x\cosh(tx)=\frac12\mathcal L_t\sinh(tu).
\]
Apply the functionals from Lemma~\ref{lem:reduction-functionals}
coefficientwise.  The evaluation functional gives
\[
  \varepsilon_\lambda(\mathcal R_x\cosh(tx))
  =\cosh(\lambda t),
  \qquad
  \varepsilon_\lambda(\sinh(tu))=G_\lambda(t),
\]
which proves the forced equation~\eqref{eq:G-forced-L}.  The zero
initial data follow
because $G_\lambda$ begins in degree $3$.  The residual functional gives
\[
  \alpha(\mathcal R_x\cosh(tx))=0,
  \qquad
  \alpha(\sinh(tu))=A(t),
\]
and hence \(\mathcal LA=0\).

By the evaluation formulas~\eqref{eq:a-c-evaluations}, with $a_1=1$
and $c_1=0$,
\[
  A=\sinh t-4G_3,\qquad E=4G_1.
\]
This proves the specializations~\eqref{eq:A-calC-specializations}; it
also gives \(\mathcal LE=8\cosh t\).  Expanding the operator
definition~\eqref{eq:L-operator} yields
\[
  \mathcal LF
  =2\cosh(2t)(F'''+3F')
   +2\sinh(2t)(3F''+F).
\]
Division by $2\cosh(2t)$ proves the normalized differential
equations~\eqref{eq:A-normalized-ode} and~\eqref{eq:G-normalized-ode}.
The initial data for $A$ follow from its odd expansion and $a_1=1$.
\end{proof}

Let $C$ and $S$ be the analytic solutions at the origin of
\begin{equation}\label{eq:second-order-ode}
  y''+\tanh(2t)y'+\frac14y=0
\end{equation}
with
\[
  C(0)=1,\quad C'(0)=0,
  \qquad
  S(0)=0,\quad S'(0)=1.
\]

\par\medskip

\begin{lemma}\label{lem:symmetric-square}
The functions $C^2$, $CS$, and $S^2$ form a fundamental system for the
homogeneous equation~\eqref{eq:A-normalized-ode}, and
\begin{align}
  A(t)&=C(t)S(t),
  \label{eq:A-CS}\\
  C(t)S'(t)-C'(t)S(t)&=(\cosh(2t))^{-1/2}.
  \label{eq:C-S-Wronskian}
\end{align}
Writing $X=\tanh(2t)$, we have
\begin{align}
  C(t)&=(\cosh(2t))^{-1/4}
  {}_2F_1\!\left(\frac18,\frac38;\frac12;X^2\right),
  \label{eq:C-hypergeometric}\\
  S(t)&=(\cosh(2t))^{-1/4}\frac{X}{2}
  {}_2F_1\!\left(\frac58,\frac78;\frac32;X^2\right),
  \label{eq:S-hypergeometric}
\end{align}
where the fourth-root branch has value $1$ at $t=0$.
\end{lemma}

\begin{proof}
For a second-order equation $y''+py'+qy=0$, direct differentiation of
a product of two solutions gives the symmetric-square equation
\begin{equation}\label{eq:general-symmetric-square}
  w'''+3pw''+(p'+4q+2p^2)w'
  +(2q'+4pq)w=0.
\end{equation}
Take $p=\tanh(2t)$ and $q=1/4$.  Since
$p'=2(1-p^2)$, the symmetric-square equation
\eqref{eq:general-symmetric-square} becomes the normalized differential
equation~\eqref{eq:A-normalized-ode}.  Thus $C^2,CS,S^2$ are solutions.
Their third-order Wronskian at $t=0$ is nonzero because it is a nonzero
multiple of $(CS'-C'S)^3$, and $CS'-C'S=1$ there.  They therefore form a
fundamental system.

The initial data of $CS$ are
\[
  (CS)(0)=0,\qquad (CS)'(0)=1,\qquad (CS)''(0)=0.
\]
Uniqueness of the formal solution of the monic differential
equation~\eqref{eq:A-normalized-ode} identifies the Taylor series of
$CS$ with $A$, proving the factorization~\eqref{eq:A-CS} and the local
convergence of $A$.
Abel's identity applied to the second-order
equation~\eqref{eq:second-order-ode} gives
\[
  (CS'-C'S)'=-\tanh(2t)(CS'-C'S).
\]
The initial Wronskian is $1$, and integration proves the Wronskian
formula~\eqref{eq:C-S-Wronskian}.

For the explicit solutions, put $z=X^2$ and use
\[
  (\cosh(2t))^{-1/4}=(1-X^2)^{1/8}.
\]
Substitution of $y=(1-X^2)^{1/8}f(X^2)$ into the second-order
equation~\eqref{eq:second-order-ode} gives
\[
  z(1-z)f''+
  \left(\frac12-\frac32z\right)f'
  -\frac3{64}f=0.
\]
The solution normalized by $f(0)=1$ is the Gauss function in the formula
\eqref{eq:C-hypergeometric} for $C$.  Similarly,
$y=(1-X^2)^{1/8}(X/2)g(X^2)$ gives
\[
  z(1-z)g''+
  \left(\frac32-\frac52z\right)g'
  -\frac{35}{64}g=0.
\]
Its normalized solution is the Gauss function in the formula
\eqref{eq:S-hypergeometric} for $S$.  Since $X/2=t+O(t^3)$, this normalization
has $S'(0)=1$.
\end{proof}

Put
\[
  \mathcal M
  =\partial_t^3+3\tanh(2t)\partial_t^2
   +3\partial_t+\tanh(2t),
\]
and set
\[
  K(t,s)=S(t)C(s)-C(t)S(s),\qquad
  W(s)=C(s)S'(s)-C'(s)S(s).
\]

\begin{lemma}[Retarded Green formula]\label{lem:retarded-kernel}
If $f$ is analytic near $0$, then the unique solution of
\[
  \mathcal MY=f,\qquad Y(0)=Y'(0)=Y''(0)=0,
\]
is
\begin{equation}\label{eq:retarded-kernel-general}
  Y(t)=\int_0^t\frac{K(t,s)^2}{2W(s)^2}f(s)\,ds.
\end{equation}
\end{lemma}

The integral is taken along a path in a sufficiently small simply
connected neighborhood of $0$ on which $C$, $S$, and $f$ are
holomorphic and $W$ is nonzero.  Its integrand is holomorphic in $s$,
so the integral is path independent.

\begin{proof}
For fixed $s$, the function $K(t,s)$ is a linear combination, in the
variable $t$, of the two solutions $C$ and $S$ of the second-order
equation~\eqref{eq:second-order-ode}.  The symmetric-square calculation in
Lemma~\ref{lem:symmetric-square} therefore gives
\[
  \mathcal M_t\bigl(K(t,s)^2\bigr)=0.
\]
At the diagonal,
\[
  K(s,s)=0,\qquad
  \partial_tK(t,s)\big|_{t=s}=W(s).
\]
It follows that
\begin{equation}\label{eq:kernel-diagonal-data}
  K(s,s)^2=\partial_t\bigl(K(t,s)^2\bigr)\big|_{t=s}=0,
  \qquad
  \partial_t^2\bigl(K(t,s)^2\bigr)\big|_{t=s}=2W(s)^2.
\end{equation}

Let $Y(t)$ denote the integral in the Green
formula~\eqref{eq:retarded-kernel-general}.
The first two diagonal identities in the kernel data
\eqref{eq:kernel-diagonal-data} show that the moving upper endpoint
contributes nothing to $Y'$ or $Y''$.  On differentiating a third time,
the final identity contributes exactly $f(t)$.  All integral terms
cancel after applying \(\mathcal M\) because
\(\mathcal M_t(K(t,s)^2)=0\).  Thus \(\mathcal MY=f\), and the zero initial
data are immediate.  Uniqueness for the monic third-order initial-value
problem proves the lemma.
\end{proof}

\begin{proposition}\label{prop:green-kernel}
For $\lambda\in\mathbb C$, the germ $G_\lambda$ at $0$ satisfies
\begin{equation}\label{eq:G-green}
  G_\lambda(t)=\frac12\int_0^t\cosh(\lambda s)
  \bigl(S(t)C(s)-C(t)S(s)\bigr)^2\,ds.
\end{equation}
In particular,
\begin{equation}\label{eq:calC-green}
  E(t)=2\int_0^t\cosh s\,
  \bigl(S(t)C(s)-C(t)S(s)\bigr)^2\,ds.
\end{equation}
\end{proposition}

\begin{proof}
The normalized differential equation~\eqref{eq:G-normalized-ode} has forcing
\[
  f(s)=\frac{\cosh(\lambda s)}{\cosh(2s)}.
\]
By the Wronskian formula~\eqref{eq:C-S-Wronskian},
\[
  W(s)^2=(\cosh(2s))^{-1}.
\]
In the Green formula~\eqref{eq:retarded-kernel-general}, the Wronskian
factor cancels the denominator $\cosh(2s)$ in the forcing.  This gives
the Green formula~\eqref{eq:G-green}, including its factor $1/2$.
The resulting analytic germ has the same zero initial
data and differential equation as the formal series $G_\lambda$, so
formal uniqueness also proves the convergence of that series near the
origin.  Finally, the specialization~\eqref{eq:calC-green} follows from
$E=4G_1$.
\end{proof}
\section{Signs and asymptotics}\label{sec:asymptotics}

Put
\begin{equation}\label{eq:H-definition}
  H(x)=-iA(ix)
  =\sum_{n\geq0}(-1)^na_{2n+1}
  \frac{x^{2n+1}}{(2n+1)!}.
\end{equation}
The imaginary-axis transform $H$ turns sign alternation into coefficient
positivity; its dominant singularities yield the asymptotic.

\begin{lemma}\label{lem:positive-transform}
For $|x|<\pi/4$,
\begin{equation}\label{eq:H-hypergeometric}
\begin{aligned}
  H(x)={}&\frac{\sin(2x)}2
  {}_2F_1\!\left(\frac18,\frac18;\frac12;\sin^2(2x)\right)\\
  &\mathrel{\phantom{=}}\times
  {}_2F_1\!\left(\frac58,\frac58;\frac32;\sin^2(2x)\right).
\end{aligned}
\end{equation}
Every nonzero Maclaurin coefficient of $H$ is positive.
\end{lemma}

\begin{proof}
Define
\[
  U(x)=C(ix),\qquad V(x)=-iS(ix).
\]
By the factorization~\eqref{eq:A-CS}, $H=UV$.
On replacing $t$ by $ix$ in the second-order
equation~\eqref{eq:second-order-ode}, both $U$ and $V$ satisfy
\begin{equation}\label{eq:imaginary-second-order}
  Y''-\tan(2x)Y'-\frac14Y=0
\end{equation}
with initial data
\[
  U(0)=1,\quad U'(0)=0,
  \qquad
  V(0)=0,\quad V'(0)=1.
\]

Write
\[
  \tan(2x)=\sum_{r\geq0}\tau_rx^{2r+1}.
\]
All $\tau_r$ are positive.  This follows inductively from the initial
value problem
\[
  T'=2(1+T^2),\qquad T(0)=0.
\]
If
\[
  U(x)=\sum_{j\geq0}u_jx^{2j},
  \qquad
  V(x)=\sum_{j\geq0}v_jx^{2j+1},
\]
then the imaginary-axis equation~\eqref{eq:imaginary-second-order} gives
\[
  (2j+2)(2j+1)u_{j+1}
  =\frac14u_j+\sum_{r=1}^{j}2r\,\tau_{j-r}u_r
\]
and
\[
  (2j+3)(2j+2)v_{j+1}
  =\frac14v_j+
   \sum_{r=0}^{j}(2r+1)\tau_{j-r}v_r.
\]
Since $u_0=v_0=1$, induction shows that every $u_j$ and $v_j$ is
strictly positive.  Every coefficient in the odd-power expansion of
their product $H=UV$ is therefore positive.

For the hypergeometric form, set $t=ix$ in the formulas
\eqref{eq:C-hypergeometric}--\eqref{eq:S-hypergeometric}.  Then
\[
  X=i\tan(2x),\qquad \cosh(2ix)=\cos(2x).
\]
Pfaff's transformation~\cite[equation~15.8.1]{NIST:DLMF}, applied with
argument
$-\tan^2(2x)$, gives
\[
  U(x)={}_2F_1\!\left(
  \frac18,\frac18;\frac12;\sin^2(2x)\right)
\]
and
\[
  V(x)=\frac{\sin(2x)}2
  {}_2F_1\!\left(
  \frac58,\frac58;\frac32;\sin^2(2x)\right).
\]
Here the powers of $\cos(2x)$ introduced by the transformation cancel
the fourth-root gauges in the formulas
\eqref{eq:C-hypergeometric}--\eqref{eq:S-hypergeometric}.
The branches are fixed by continuation from $x=0$.
Multiplication proves the hypergeometric representation
\eqref{eq:H-hypergeometric}.
\end{proof}

\begin{lemma}[Analytic continuation]\label{lem:H-slit-continuation}
Set $\rho=\pi/4$.  The function $H$ satisfies
\begin{equation}\label{eq:H-third-order}
  H'''-3\tan(2x)H''-3H'+\tan(2x)H=0.
\end{equation}
For $\rho<R<3\rho$, it extends to a single-valued
analytic function on
\[
  \Omega_R=
  \{x\in\mathbb C\bigm||x|<R\}
  \setminus\bigl([\rho,R)\cup(-R,-\rho]\bigr).
\]
The possible finite singularities of a continued solution lie in
\[
  \left\{\frac{(2k+1)\pi}{4}:k\in\mathbb Z\right\}.
\]
In particular, the only possible singularities of $H$ on
$|x|=\rho$ are $\pm\rho$, and the next possible finite singularities
have modulus $3\rho$.
\end{lemma}

\begin{proof}
The differential equation~\eqref{eq:H-third-order} follows either by
replacing $t$ with $ix$ in the normalized equation
\eqref{eq:A-normalized-ode}, or by taking the symmetric square of the
imaginary-axis equation~\eqref{eq:imaginary-second-order}.
Its coefficients are meromorphic,
with poles precisely at the zeros of $\cos(2x)$, namely the displayed
real points.

The domain $\Omega_R$ contains no such pole.  It is star-shaped about
$0$: a radial segment from $0$ can meet one of the removed intervals
only when its endpoint lies on that interval.  Hence $\Omega_R$ is
simply connected.  Standard analytic continuation for a linear
differential equation extends the germ of $H$ along every path in
$\Omega_R$, and the monodromy theorem makes the continuation
single-valued.  The location assertions follow from the list of poles.
\end{proof}

\begin{lemma}\label{lem:H-dominant-expansions}
The points $\pm\rho$ are the only singularities of $H$ on
$|x|=\rho$.  For $\sigma\in\{+1,-1\}$, choose
$(1-\sigma x/\rho)^{1/2}$ positive for real $x\in(-\rho,\rho)$.
There is a function $H_\sigma$, holomorphic at $\sigma\rho$, such that,
uniformly in every fixed dented sector at $\sigma\rho$,
\begin{equation}\label{eq:H-sigma-expansion}
  H(x)=H_\sigma(x)-\sigma\sqrt{\pi}\,
  (1-\sigma x/\rho)^{1/2}
  +O\!\left(|1-\sigma x/\rho|^{5/2}\right)
  \qquad(x\to\sigma\rho).
\end{equation}
\end{lemma}

\begin{proof}
Set
\[
  F_1(z)={}_2F_1\!\left(\frac18,\frac18;\frac12;z\right),
  \qquad
  F_2(z)={}_2F_1\!\left(\frac58,\frac58;\frac32;z\right).
\]
For both functions, the exponent difference $c-a-b$ at $z=1$ is
$1/4$.  The connection formula at
$z=1$~\cite[equation~15.8.4]{NIST:DLMF}, converted from the normalized
DLMF notation to the standard ${}_2F_1$, therefore gives, with
$\epsilon=1-z$,
\[
  F_j(z)=A_j\Phi_j(\epsilon)
  +B_j\epsilon^{1/4}\Psi_j(\epsilon)
  \qquad(j=1,2),
\]
where $\Phi_j$ and $\Psi_j$ are holomorphic at $0$ and have value $1$
there.  The four connection coefficients are
\[
\begin{array}{ll}
  A_1=\dfrac{\Gamma(1/2)\Gamma(1/4)}{\Gamma(3/8)^2},
  &
  B_1=\dfrac{\Gamma(1/2)\Gamma(-1/4)}{\Gamma(1/8)^2},
  \\[1.2em]
  A_2=\dfrac{\Gamma(3/2)\Gamma(1/4)}{\Gamma(7/8)^2},
  &
  B_2=\dfrac{\Gamma(3/2)\Gamma(-1/4)}{\Gamma(5/8)^2}.
\end{array}
\]
Consequently, the coefficient of the first nonintegral power in
$F_1F_2$ is
\[
  K=A_1B_2+B_1A_2.
\]

We simplify this constant before pulling back to the $x$-plane.
The recurrence and reflection identities for the gamma function,
the latter in DLMF equation~5.5.3~\cite[equation~5.5.3]{NIST:DLMF}, give
\[
  \Gamma(-1/4)=-4\Gamma(3/4),
  \qquad
  \Gamma(1/4)\Gamma(3/4)=\pi\sqrt2.
\]
Since $\Gamma(1/2)\Gamma(3/2)=\pi/2$, it follows that
\[
\begin{aligned}
  K
  ={}&-2\pi^2\sqrt2
  \left\{
  \frac{1}{\Gamma(3/8)^2\Gamma(5/8)^2}
  +\frac{1}{\Gamma(1/8)^2\Gamma(7/8)^2}
  \right\}\\
  ={}&-2\sqrt2.
\end{aligned}
\]
Indeed, one more use of reflection changes the expression in braces to
\[
  \frac{
  \sin^2(3\pi/8)+\sin^2(\pi/8)}{\pi^2}
  =\frac1{\pi^2}.
\]

Now let $x\to\rho$ and write
\[
  w=1-\frac{x}{\rho},
  \qquad
  z=\sin^2(2x),
  \qquad
  \epsilon=1-z=\cos^2(2x).
\]
On the branch inherited from the interval $(-\rho,\rho)$,
\[
  \epsilon^{1/4}=(\cos(2x))^{1/2}
  =\left(\frac{\pi}{2}\right)^{1/2}
  w^{1/2}\bigl(1+O(w^2)\bigr),
\]
whereas
\[
  \frac{\sin(2x)}{2}=\frac12+O(w^2).
\]
The product of the two $\epsilon^{1/4}$ terms in the connection formula
has exponent $\epsilon^{1/2}$; after the pullback it is locally the
holomorphic function $\cos(2x)$ times a power series in
$\cos^2(2x)$.  The terms with integral powers of $\epsilon$ are likewise
holomorphic in $x$.  They can all be absorbed into $H_{+1}(x)$.

The remaining cross terms equal
\[
  K\epsilon^{1/4}\bigl(1+O(\epsilon)\bigr).
\]
Using the hypergeometric representation~\eqref{eq:H-hypergeometric},
their leading coefficient in the
$w$-plane is
\[
  \frac12K\sqrt{\frac{\pi}{2}}=-\sqrt{\pi}.
\]
Because $\epsilon=O(w^2)$ and $\sin(2x)$ has no linear term at $\rho$,
the next nonholomorphic power is $w^{5/2}$; there is no $w^{3/2}$
term.  This proves the case $\sigma=+1$ of the local
expansion~\eqref{eq:H-sigma-expansion}.  After the pullback, the
convergent connection series, with the square root fixed by $w>0$,
extend by analytic continuation throughout the local slit
$x$-neighborhood.  The remainder estimate is therefore uniform on
every fixed closed dented subsector.

The function $H$ is odd by its definition~\eqref{eq:H-definition}.
Applying the positive-endpoint expansion to $-x$ gives the case
$\sigma=-1$.  The
nonzero square-root coefficients show that both endpoints are
nonremovable.  Lemma~\ref{lem:H-slit-continuation} excludes every other
point on $|x|=\rho$.
\end{proof}

\begin{theorem}\label{thm:sign-asymptotic}
For $n\geq0$,
\[
  (-1)^na_{2n+1}>0.
\]
If $m=2n+1$, then, as $n\to\infty$,
\begin{equation}\label{eq:a-two-term-asymptotic}
  (-1)^na_m
  =m!\left(\frac4\pi\right)^m m^{-3/2}
  \left(1+\frac{3}{8m}+O(m^{-2})\right).
\end{equation}
\end{theorem}

\begin{proof}
The sign assertion follows from Lemma~\ref{lem:positive-transform} and
the definition~\eqref{eq:H-definition} of $H$.

For the asymptotic, the standard coefficient
scale~\cite[Theorem~VI.1]{FlajoletSedgewick2009} gives
\begin{equation}\label{eq:square-root-coefficient}
  [z^m](1-z)^{1/2}
  =-\frac{1}{2\sqrt{\pi}}m^{-3/2}
  \left(1+\frac{3}{8m}+O(m^{-2})\right).
\end{equation}
Choose $\rho<R<3\rho$ and $0<\theta<\pi/2$.
The double-indented domain
\[
  \mathcal D=\{x\in\mathbb C:|x|<R,\ x\ne\pm\rho,
  \ |\arg(x-\rho)|>\theta,\ |\arg(-x-\rho)|>\theta\}
\]
lies in $\Omega_R$.  Thus Lemma~\ref{lem:H-slit-continuation}
gives a common continuation domain for both singularities, and the
sectorial expansions in Lemma~\ref{lem:H-dominant-expansions}
hold uniformly there near each endpoint.
In each local expansion, replace $H_\sigma$ by its quadratic Taylor
polynomial in $1-\sigma x/\rho$.  The discarded holomorphic terms
are $O(|1-\sigma x/\rho|^3)$ and are absorbed into the remainder
of order $5/2$.
The error-transfer and multiple-singularity theorems
\cite[Theorems~VI.3 and~VI.5]{FlajoletSedgewick2009}
therefore apply: the local Taylor polynomials contribute no
coefficients for $m>2$, while the remainders contribute
$O(\rho^{-m}m^{-7/2})$.
From the local
expansion~\eqref{eq:H-sigma-expansion} and the coefficient
estimate~\eqref{eq:square-root-coefficient}, the contribution from
$+\rho$ is
\[
  \frac12\rho^{-m}m^{-3/2}
  \left(1+\frac{3}{8m}+O(m^{-2})\right).
\]
The expansion at $-\rho$ contributes
\[
  -\frac12(-\rho)^{-m}m^{-3/2}
  \left(1+\frac{3}{8m}+O(m^{-2})\right).
\]
Adding the two contributions gives
\[
  [x^m]H(x)
  =\frac{1-(-1)^m}{2}\rho^{-m}m^{-3/2}
  \left(1+\frac{3}{8m}+O(m^{-2})\right).
\]
For $m=2n+1$, the parity factor is $1$.  Since
$\rho^{-1}=4/\pi$ and
\[
  [x^m]H(x)=\frac{(-1)^na_m}{m!},
\]
asymptotic formula~\eqref{eq:a-two-term-asymptotic} follows.
\end{proof}
\section{Prime-power refinements}\label{sec:endpoints}

We apply $P_n$ to the half- and full-range truncations of $t_k$.
The exact endpoint formulas follow from the HMZ telescoping identity,
while the prime-power binomial congruences are due to Carlitz and Cai.

For an odd positive integer \(N\), define
\[
  S_m^{\mathrm h}(N)=\sum_{k=0}^{(N-1)/2}(4k+1)^m t_k,
  \qquad
  S_m^{\mathrm f}(N)=\sum_{k=0}^{N-1}(4k+1)^m t_k.
\]
For \(n\geq1\), put
\[
  \mathcal D_n^{\mathrm h}(N)
  =S_{2n+1}^{\mathrm h}(N)-a_{2n+1}S_1^{\mathrm h}(N),
  \qquad
  \mathcal D_n^{\mathrm f}(N)
  =S_{2n+1}^{\mathrm f}(N)-a_{2n+1}S_1^{\mathrm f}(N).
\]
Also put
\[
  M_N=(-1)^{(N-1)/2}\binom{N-1}{(N-1)/2},
  \qquad
  J_N=\binom{2N-1}{N-1}.
\]

\begin{proposition}\label{prop:exact-endpoints}
For $n\geq1$ and odd $N\geq1$,
\begin{align}
  \mathcal D_n^{\mathrm h}(N)
  &=4P_n(2N+1)N^3 8^{1-N}M_N^3,
  \label{eq:half-exact}\\
  \mathcal D_n^{\mathrm f}(N)
  &=4P_n(4N-1)N^3 64^{1-N}J_N^3.
  \label{eq:full-exact}
\end{align}
\end{proposition}

\begin{proof}
Let \(h=(N-1)/2\) and \(\omega=h+1=(N+1)/2\).
Summing the telescoping identity~\eqref{eq:canonical-telescope} from
\(k=0\) to \(k=h\) leaves only its upper boundary, so
\[
  \mathcal D_n^{\mathrm h}(N)
  =-32\omega^3P_n(2N+1)t_\omega.
\]
The elementary identity
\[
  \binom{N+1}{\omega}
  =\frac{2N}{\omega}\binom{N-1}{h}
\]
and the definition of \(t_\omega\) reduce this expression to
\[
  4P_n(2N+1)N^3 8^{1-N}
  \left((-1)^h\binom{N-1}{h}\right)^3,
\]
which proves the half-range formula~\eqref{eq:half-exact}.

For the full range, summation through \(k=N-1\) gives
\[
  \mathcal D_n^{\mathrm f}(N)
  =-32N^3P_n(4N-1)t_N.
\]
Since \(N\) is odd and \(\binom{2N}{N}=2J_N\), the last expression is
the right-hand side of the full-range formula~\eqref{eq:full-exact}.
\end{proof}

We use the Bernoulli convention
\[
  \frac{x}{e^x-1}=\sum_{j\geq0}B_j\frac{x^j}{j!}.
\]

\par\medskip

\begin{lemma}\label{lem:prime-power-binomial}
Let $p\geq5$ be prime, $r\geq1$, and $N=p^r$.  Then
$B_{p-3}\in\mathbb Z_p$, and in $\mathbb Z_p$,
\begin{align}
  M_N
  &\equiv4^{N-1}
  \left(1+\frac{1}{12}B_{p-3}p^3\right)
  \pmod{p^4},
  \label{eq:morley-prime-power}\\
  J_N
  &\equiv1-\frac{2}{3}B_{p-3}p^3
  \pmod{p^4}.
  \label{eq:glaisher-prime-power}
\end{align}
\end{lemma}

\begin{proof}
The von Staudt--Clausen theorem~\cite[equation~24.10.1]{NIST:DLMF}
gives $B_{p-3}\in\mathbb Z_p$, since $p-1\nmid p-3$ for $p\geq5$.
Carlitz's refined Morley congruence~\cite[equation~(3.1)]{Carlitz1953Glaisher}
gives the base case of the Morley congruence~\eqref{eq:morley-prime-power}.
Cai's half-binomial level ratio~\cite[Corollary~3]{Cai2002EulerQuotients}
gives, for \(s\geq2\),
\[
  \frac{M_{p^s}}{M_{p^{s-1}}}
  \equiv4^{\varphi(p^s)}\pmod{p^{3s}}.
\]
Multiplying these ratios for \(2\leq s\leq r\) and using
\[
  \sum_{s=2}^{r}\varphi(p^s)=p^r-p
\]
proves the Morley congruence~\eqref{eq:morley-prime-power} modulo \(p^4\).

For the full range, Carlitz's formula~\cite[equation~(4.2), with
\(k=2\)]{Carlitz1953Glaisher} gives the base case of the Glaisher
congruence~\eqref{eq:glaisher-prime-power}.
Cai's Theorem~3, specialized to \(n=p^s\), \(u=2\), and \(v=1\), yields
\[
  \frac{J_{p^s}}{J_{p^{s-1}}}\equiv1\pmod{p^{3s}}
  \qquad(s\geq2).
\]
Thus \(J_{p^r}\equiv J_p\pmod{p^4}\), proving the Glaisher
congruence~\eqref{eq:glaisher-prime-power}.
\end{proof}

\begin{theorem}\label{thm:endpoint-refinements}
Let $p\geq5$ be prime, $r,n\geq1$, and $N=p^r$.  In $\mathbb Z_p$,
\begin{align}
  \mathcal D_n^{\mathrm h}(N)
  &\equiv4P_n(2N+1)8^{N-1}N^3
    +P_n(1)B_{p-3}p^3N^3
  \pmod{p^{3r+4}},
  \label{eq:half-refined}\\
  \mathcal D_n^{\mathrm f}(N)
  &\equiv4P_n(4N-1)64^{1-N}N^3
    -8P_n(1)B_{p-3}p^3N^3
  \pmod{p^{3r+4}}.
  \label{eq:full-refined}
\end{align}
Here \(64^{1-N}\) is interpreted as a unit of \(\mathbb Z_p\).
No relation between $p$ and $n$ is required.
\end{theorem}

\begin{proof}
Cubing the Morley congruence~\eqref{eq:morley-prime-power} gives
\[
  M_N^3
  \equiv4^{3(N-1)}
  \left(1+\frac14B_{p-3}p^3\right)
  \pmod{p^4}.
\]
Substitution in the exact half-range identity~\eqref{eq:half-exact} therefore yields
\begin{align*}
  \mathcal D_n^{\mathrm h}(N)
  \equiv{}&4P_n(2N+1)8^{N-1}N^3\\
  &{}+P_n(2N+1)8^{N-1}B_{p-3}p^3N^3
  \pmod{p^{3r+4}}.
\end{align*}
Since \(P_n(2N+1)\equiv P_n(1)\pmod p\) and
\(8^{N-1}\equiv1\pmod p\), the second term reduces to the correction in
the half-range refinement~\eqref{eq:half-refined}.

Similarly, the Glaisher congruence~\eqref{eq:glaisher-prime-power} gives
\[
  J_N^3\equiv1-2B_{p-3}p^3\pmod{p^4}.
\]
Insert this expansion in the exact full-range
formula~\eqref{eq:full-exact}.
The congruences
\[
  P_n(4N-1)\equiv P_n(-1)=P_n(1)\pmod p,
  \qquad
  64^{1-N}\equiv1\pmod p
\]
then give the full-range refinement~\eqref{eq:full-refined}.
In both ranges, the factor \(N^3=p^{3r}\) raises a relative error
modulo \(p^4\) to the displayed modulus.
\end{proof}

Jana and Kalita~\cite{JanaKalita2021} proved Guo's cubic
conjecture~\cite[Conjecture~4.2]{Guo2017Generalizations}; Jana and
Karmakar later generalized the finite identity behind their proof
\cite{JanaKarmakar2025}.
For a prime $p\geq5$, an integer $r\geq1$, and $N=p^r$, define
\[
  Q_r^{\mathrm h}
  =\sum_{k=0}^{(N-1)/2}
  (4k+1)(4k^2+2k+1)t_k
\]
and
\[
  Q_r^{\mathrm f}
  =\sum_{k=0}^{N-1}
  (4k+1)(4k^2+2k+1)t_k.
\]
Specializing Theorem~\ref{thm:endpoint-refinements} gives the following
Bernoulli refinement.

\begin{corollary}\label{cor:cubic}
Let $p\geq5$ be prime, $r\geq1$, and $N=p^r$.  Then
\begin{align*}
  Q_r^{\mathrm h}
  &\equiv8^{N-1}N^3
    +\frac14B_{p-3}p^3N^3
  \pmod{p^{3r+4}},\\
  Q_r^{\mathrm f}
  &\equiv64^{1-N}N^3
    -2B_{p-3}p^3N^3
  \pmod{p^{3r+4}}.
\end{align*}
\end{corollary}

\begin{proof}
The identities \(P_1=1\) and \(a_3=-3\) follow from
Proposition~\ref{prop:canonical-reduction}.
Since
\[
  4(4k+1)(4k^2+2k+1)
  =(4k+1)^3+3(4k+1),
\]
we have
\[
  4Q_r^{\mathrm h}=\mathcal D_1^{\mathrm h}(N),
  \qquad
  4Q_r^{\mathrm f}=\mathcal D_1^{\mathrm f}(N).
\]
The result follows from Theorem~\ref{thm:endpoint-refinements} after
division by the \(p\)-adic unit \(4\).
\end{proof}

Proposition~\ref{prop:exact-endpoints} and
Lemma~\ref{lem:prime-power-binomial} collect these known ingredients.
Their all-weight, two-range combination in
Theorem~\ref{thm:endpoint-refinements} is the new conclusion.

The coefficient law and analytic formulas suggest two further questions:
whether comparably explicit coefficient laws hold modulo higher powers
of $2$, and which other polynomial reductions admit a symmetric-square
description.  The present arguments establish these structures only for
the cubic reduction operator considered here.

\section*{Statements and Declarations}
\noindent\textbf{Funding.}
No funding was received to assist with the preparation of this manuscript.

\noindent\textbf{Competing interests.}
The author has no relevant financial or non-financial interests to disclose.

\noindent\textbf{Data availability.}
Data sharing is not applicable to this article, as no datasets were
generated or analyzed.

\noindent\textbf{Use of generative AI.}
The author used OpenAI Codex for language editing, drafting, and
mathematical and reference checks, and takes responsibility for the
final content.

\end{document}